\documentclass[11pt,a4paper]{article}
\usepackage[margin=21mm,top=16mm,bottom=16mm]{geometry}
\IfFileExists{cp1251.def}{\usepackage[cp1251]{inputenc}}{\usepackage[ascii]{inputenc}}
\usepackage[T1]{fontenc}
\usepackage{lmodern}
\usepackage{amsmath,amssymb,amsthm}
\usepackage[english]{babel}
\usepackage[expansion=false]{microtype}
\usepackage{hyperref}
\hypersetup{hidelinks,pdfauthor={Alexander O. Ivanov; Alexey A. Tuzhilin},pdftitle={The Steiner Ratio of Two-Dimensional Alexandrov Spaces of Nonnegative Curvature: A Reduction to the Flat-Disk Extension Theorem}}
\usepackage{tikz}
\usetikzlibrary{calc}
\newtheorem{theorem}{Theorem}
\newtheorem{lemma}[theorem]{Lemma}
\theoremstyle{remark}
\newtheorem*{remark}{Remark}
\newcommand{\MST}{\operatorname{MST}}
\newcommand{\SMT}{\operatorname{SMT}}
\newcommand{\sr}{\operatorname{sr}}
\newcommand{\R}{\mathbb R}
\newcommand{\Qcal}{\mathcal C}
\newcommand{\lipK}{\frac{2}{\sqrt{3}}}

\title{The Steiner Ratio of Two-Dimensional Alexandrov Spaces of Nonnegative Curvature: A Reduction to the Flat-Disk Extension Theorem}
\author{Alexander~O.~Ivanov \and Alexey~A.~Tuzhilin}
\date{}
\begin{document}
\setlength{\abovedisplayskip}{8pt plus 2pt minus 3pt}
\setlength{\belowdisplayskip}{8pt plus 2pt minus 3pt}
\maketitle
\vspace{-2em}
\begin{abstract}
We reduce the sharp Steiner ratio problem for complete two-dimensional Alexandrov spaces of nonnegative curvature to the intrinsic flat-disk extension theorem of G.~Tong (Theorem~3.1 of his preprint, 19 December 2026), using the boundary-preserving compression constructed by Naya and Innami. Subject to that disk theorem, the ratio is $\sqrt3/2$, and a simultaneous extension of the signed ultrametric cut potentials with constant $2/\sqrt3$ exists. The argument includes spaces with boundary, nonorientable and noncompact surfaces, and intrinsic boundaries of convex sets. On polyhedral spheres and on Euclidean cones of angle $0<\alpha\leq2\pi$, the extension can be chosen affine along any fixed geodesic minimum spanning tree. We also give exact finite metric models of unbounded convex surfaces. The proof uses cutting along an embedded spanning tree, preservation of bottleneck distances, compactness of probability coordinates, doubling and amenable coverings. The reduction is mathematical; an independent end-to-end Lean verification is not claimed.
\end{abstract}
\noindent\textbf{Keywords:} Steiner ratio, Alexandrov spaces, nonnegative curvature, ultrametric, minimum spanning tree.\par
\noindent\textbf{MSC 2020:} 51F30, 51M16, 05C05.

\medskip\noindent\textit{Acknowledgment.} The authors thank ChatGPT (OpenAI) for assistance with the development, examination and writing of the manuscript, and with drafts of the Lean formalization. Codex was used for local compilation and revision of proof scripts. The mathematical claims and references require the authors' review.

\section{Introduction and main results}
By an Alexandrov space we mean a connected, complete, locally compact geodesic space with curvature bounded below in the sense of triangle comparison. The notation $\operatorname{Alex}^{2}(0)$ refers to such spaces of Hausdorff dimension two with curvature bounded below by zero; a boundary is allowed.

For a finite set $P\subset X$ in a metric space, denote by $\MST_X(P)$ the minimum weight of a tree with vertex set $P$, and by $\SMT_X(P)$ the infimum of the weights of finite trees whose vertex sets contain $P$ and lie in $X$. The weight of an edge is the distance between its endpoints. Set
\[
 \sr(X)=\inf_{P\subset X,\ 2\leq|P|<\infty}\frac{\SMT_X(P)}{\MST_X(P)}.
\]
In the plane, an equilateral triangle gives the upper bound $\sqrt3/2$; the corresponding lower bound is the Gilbert--Pollak conjecture \cite{GP}. Naya and Innami \cite{NI} established a comparison for polygonal disks and strongly convex regions; it does not in itself assert a global inequality for an arbitrary complete surface. Here we overcome this limitation by using simultaneous extension of potentials from Tong's preprint \cite{Tong}.

\begin{theorem}\label{thm:main}
Assuming the disk extension Theorem~3.1 of the preprint \cite{Tong} (Lemma~\ref{lem:Tong} below), and using the boundary-preserving form of the Naya--Innami construction (Lemma~\ref{lem:NI}), for every $X\in\operatorname{Alex}^{2}(0)$ we have
\[
 \boxed{\sr(X)=\frac{\sqrt3}{2}.}
\]
\end{theorem}

In particular, the theorem covers Euclidean cones of total angle at most $2\pi$, convex surfaces in $\R^3$ with their intrinsic metrics, doubles of planar convex regions, flat tori and Klein bottles, and projective planes of nonnegative curvature. If the boundary of a convex set is disconnected, the assertion applies to each of its connected components with its intrinsic metric.

Below we derive a stronger property. For a finite set $P\subset X$, let $b_P$ denote the bottleneck ultrametric (defined in Section~\ref{sec:ultra}), $\Delta_P$ the probability simplex, and $N_{b_P}$ the signed-cut norm.
\begin{theorem}\label{thm:extension}
Under the same premise, for each $X\in\operatorname{Alex}^{2}(0)$ and every finite $P\subset X$, $|P|\geq2$, there exists a map $\psi:X\to\Delta_P$ such that
\[
 \psi(p)=e_p\quad(p\in P),\qquad
 N_{b_P}(\psi(x)-\psi(y))\leq\frac{2}{\sqrt3}d_X(x,y).
\]
\end{theorem}
Theorem~\ref{thm:extension} does not assert that the map is affine on an arbitrarily preassigned MST of a general Alexandrov space. This will be established on a polyhedral sphere and on a Euclidean cone of angle at most $2\pi$. Tong's result is cited in the version dated 19 December 2026; it is his theorem for intrinsic metrics of disks, rather than merely the assertion about the planar Steiner ratio, that is the external preprint premise of both results. The compression step uses the full boundary-preserving construction of \cite{NI}, not only its comparison of numerical tree lengths.
\section{The ultrametric and external results}\label{sec:ultra}
On a finite metric space $(Q,d)$, consider the bottleneck ultrametric
\[
 b_Q(p,q)=\min_{p=p_0,\ldots,p_m=q}\ \max_{1\leq j\leq m}d(p_{j-1},p_j),
 \qquad b_Q(p,p)=0.
\]
It satisfies $b_Q\leq d$ and the strong triangle inequality. Call an edge $pq$ admissible if it belongs to at least one MST on $Q$. By Kruskal's criterion, this is equivalent to $d(p,q)=b_Q(p,q)$. Indeed, if a path of shorter edges exists, adding $pq$ to that path forms a cycle on which $pq$ is the unique heaviest edge. Otherwise, Kruskal's algorithm can select $pq$ first among edges of the same weight.

Let $\Qcal_t$ be the partition of $Q$ into equivalence classes of the relation $b_Q(p,q)\leq t$. Then
\begin{equation}\label{eq:kruskal}
 \MST(Q)=\int_0^\infty (|\Qcal_t|-1)\,dt.
\end{equation}
Indeed, for any MST $A$, the components of the subgraph consisting of edges of weight at most $t$ coincide with the classes $\Qcal_t$. The number of components minus one equals the number of edges of $A$ with weight greater than $t$. Integration yields \eqref{eq:kruskal}. In particular, $b_Q(p,q)$ is the maximum edge weight on the path from $p$ to $q$ in any MST.

\begin{lemma}[Preservation of the ultrametric]\label{lem:preserve}
Let $d'$ and $d$ be metrics on the same finite set $Q$, with $d'\leq d$ and $\MST_{d'}(Q)=\MST_d(Q)$. Then $b_{d'}=b_d$.
\end{lemma}
\begin{proof}
If $A$ is an MST for $d$, then
\[
 \MST_{d'}(Q)\leq\sum_{e\in E(A)}d'(e)
 \leq\sum_{e\in E(A)}d(e)=\MST_d(Q).
\]
Equality of the outer terms implies equality of every weight $d'(e)=d(e)$ on $A$ and minimality of $A$ for $d'$. The expression for the ultrametric in terms of the maximum weight along a path in $A$ completes the proof.
\end{proof}
\noindent An alternative proof, useful for the finite formalization, follows directly from \eqref{eq:kruskal}. Monotonicity gives $b_{d'}\leq b_d$, so at each threshold the partition for $d'$ is coarser than that for $d$. If $b_{d'}(p,q)<b_d(p,q)$ for some pair, then throughout the nonempty interval $[b_{d'}(p,q),b_d(p,q))$ the coarsening is strict and the number of classes drops by at least one. Integration contradicts equality of the MST weights. This argument also applies to symmetric nonnegative weight tables with zero diagonal, without the triangle inequality, interpreting the bottleneck as a pseudoultrametric.

\subsection{Contraction of a polygonal disk}
Here a polygonal disk means a compact metric disk whose interior is locally an Alexandrov surface and whose boundary consists of minimizing geodesic sides with half-plane neighborhoods at interior points of the sides. Angles at boundary vertices may exceed $\pi$. Thus the nonnegative curvature condition concerns the interior of the disk, not its boundary.

We use the following consequence of the construction of Naya and Innami \cite[pp.~132, 136, 144, conditions (P1)--(P5), Lemmas 21--23 and 25]{NI}.
\begin{lemma}[Naya--Innami]\label{lem:NI}
Let $D$ be a polygonal disk of nonnegative interior curvature, and let $V$ be its set of boundary vertices. If every boundary side belongs to some MST on $V$ in the intrinsic metric of $D$, then there exist a flat polygonal disk $D'$ and a nonexpanding map $F:D\to D'$ which preserves the order of boundary vertices and the arclength parameter of each side and satisfies
\[
 \MST_{D'}(F(V))=\MST_D(V).
\]
The disk $D'$ admits a triangulation without interior vertices, with possible overlaps when developed into the plane.
\end{lemma}
Here is the extraction of this statement from \cite{NI}. A compression map is defined on p.~136 as a surjective nonexpanding map preserving boundary arclength. Since every chosen boundary side is a realization of an admissible edge, the union of all geodesic MST realizations contains the boundary. Lemma~10 (pp.~143--144) therefore permits $D_0=D$. Conditions (P1)--(P5) on p.~144 fix the boundary occurrences and retain the original MST topologies and weights; in particular, Lemma~12 gives equality of the MST weights. Lemma~21 (p.~151) retains the compression in the chain limit, Lemma~22 supplies a maximal element, and Lemma~23 forces its interior to have constant curvature zero. Lemma~25 (pp.~154--155) supplies a triangulation by diagonals. These are precisely the conclusions used here. In particular we rely on the nondegeneracy and disk-topology assertions of the chain-limit construction in Lemmas~14--21; we do not infer a compression map solely from the numerical assertion of Theorem~1.

\subsection{Simultaneous extension of potentials}
Let $I$ be a finite set with ultrametric $b$, $|I|\geq2$. For $\varnothing\ne B\subsetneq I$, set
\begin{equation}\label{eq:f}
 f_B(i)=\begin{cases}
 \tfrac12\min_{j\notin B}b(i,j),& i\in B,\\
 -\tfrac12\min_{j\in B}b(i,j),&i\notin B.
 \end{cases}
\end{equation}
Denote the probability simplex in $\R^I$ by $\Delta_I$, and its vertices by $e_i$. For $z\in\R^I$ with $\sum_i z_i=0$ define
\[
 N_b(z)=\max_{\varnothing\ne B\subsetneq I}\left|\sum_{i\in I}f_B(i)z_i\right|.
\]
The following result is Theorem 3.1 of \cite{Tong} (p.~9; definitions in Section 2).
\begin{lemma}[Tong]\label{lem:Tong}
Let $X$ be an abstract polygonal disk triangulated by Euclidean triangles without interior vertices. Its boundary vertices $v$ are assigned labels $\lambda(v)\in I$, and assume that
\begin{equation}\label{eq:admiss}
 d_X(v,w)\geq b(\lambda(v),\lambda(w))
\end{equation}
for all boundary vertices. Labels may be repeated, and the theorem also allows the zero-area presentations specified in Section~5.1 of \cite{Tong}. Then there exists a continuous map $\varphi:X\to\Delta_I$ such that $\varphi(v)=e_{\lambda(v)}$ and
\begin{equation}\label{eq:tongbound}
 N_b(\varphi(x)-\varphi(y))\leq Kd_X(x,y),\qquad K=\lipK.
\end{equation}
On each boundary side $vw$ for which equality holds in \eqref{eq:admiss}, the map is affine in the arclength parameter, namely $\varphi(x_t)=(1-t)e_{\lambda(v)}+te_{\lambda(w)}$ for $0\leq t\leq1$.
\end{lemma}
Overlap of distinct triangles in a development into the plane is allowed. We spell out the passage from Lemma \ref{lem:NI} to the precise presentation in Section~5.1 of \cite{Tong}. Give the flat compressed disk its orientation and number its boundary occurrences in the induced cyclic order (not by their labels). The triangulation by diagonals from \cite[Lemma~25]{NI} is an abstract polygon triangulation: its dual graph is connected, and with $n$ boundary vertices there are $n-2$ triangles and $n-3$ interior edges by Euler's formula and the edge-incidence count. Thus the dual graph is a tree. Develop one triangle by an orientation-preserving Euclidean isometry. Successively develop each adjacent triangle across the common edge, on its opposite side. There is no cycle of faces to impose a second choice. Furthermore the triangles incident to any one boundary occurrence form a connected path in the dual graph, by the interval structure of its link. Their developments therefore agree at that occurrence. We obtain a single plane position for each occurrence, with every triangle developed in the consistent orientation. In the increasing order of its three cyclic indices each face is positively oriented: the same abstract diagonal triangulation may be drawn in a convex reference polygon with these indices in counterclockwise order, which induces exactly the same face orientation.

On the abstract union of the face simplices, the barycentric map on every face is its Euclidean face chart. The gluing identifies precisely the corresponding barycentric coordinates on common sides or vertices. Thus the face-chain lengths in the compressed disk equal the costs of Tong's walks, in both directions. Taking infima identifies the intrinsic metric of the compressed disk with the metric in Section~5.1, including its corner distances and the arclength parameter of each boundary side. In particular the positive presentation is the required one, regardless of overlaps in its planar development: coincident plane coordinates of unrelated occurrences are not identified merely because they coincide in the plane. This is the author-side identification needed to invoke Lemma \ref{lem:Tong}.

\section{Group potentials and the lower bound}
Let $X$ be a metric space, $P\subset X$ a finite set with $|P|\geq2$, and suppose there exists a map $\psi:X\to\Delta_P$ with values $\psi(p)=e_p$ and Lipschitz constant $K=2/\sqrt3$ in the norm $N_{b_P}$. We use only the original label set $P$ and its ultrametric $b_P$. Let $\mathcal C_t$ be the partition of $P$ into classes at threshold $t$. For $B\subset P$ and $C\in\mathcal C_t$, set
\[
 \tau_C(B)=\begin{cases}
 0,&C\cap B=\varnothing,\\
 1,&C\subset B,\\
 1/2,&\text{otherwise}.
 \end{cases}
\]
Introduce group potentials as in \cite[Section 7]{Tong}:
\begin{equation}\label{eq:g}
 g_B(i)=-\int_0^\infty\sum_{\substack{C\in\mathcal C_t\\ i\notin C}}\tau_C(B)\,dt,
 \qquad G_B(x)=\sum_{i\in P}\psi_i(x)g_B(i).
\end{equation}
The integrals are finite because above the diameter of $b_P$ there is a single class $P$. Each integral is a finite sum over intervals between consecutive distinct values of the ultrametric.

\begin{lemma}\label{lem:properties}
For all $x,y\in X$ and $B,B_j\subset P$, the following hold:
\begin{align}
 |G_B(x)-G_B(y)|&\leq Kd_X(x,y),\label{eq:lipG}\\
 G_{\bigcup_j B_j}(x)&\geq\sum_jG_{B_j}(x),\label{eq:super}\\
 G_P(x)&=-\MST_X(P),\label{eq:all}\\
 G_{\{p\}}(p)&=0\quad(p\in P).\label{eq:atlabel}
\end{align}
\end{lemma}
\begin{proof}
For a nonempty proper subset $B$, the function $g_B$ differs from the signed potential $f_B$ by a constant. Indeed, the integrand in \eqref{eq:g} equals $\tau_{C_i(t)}(B)-\sum_{C\in\mathcal C_t}\tau_C(B)$, where $C_i(t)$ contains $i$. Before the first merger with a label from the opposite group, at level $a_i=\min\{b_P(i,j):j\text{ on the opposite side of the cut}\}$, the value of $\tau_{C_i(t)}(B)$ is $1$ or $0$; after the merger it equals $1/2$. The integral of $\tau_{C_i(t)}(B)-1/2$ up to the diameter of $b_P$ is $f_B(i)$. The remaining terms are independent of $i$. The coordinates of $\psi$ sum to one, so \eqref{eq:lipG} follows from the Lipschitz property of $\psi$. The empty and full cuts give constant functions.

The inequality $\tau_C(\bigcup_j B_j)\leq\sum_j\tau_C(B_j)$ follows from the definition: if the union covers $C$, then either one group covers $C$ or at least two groups meet it. Taking account of the minus sign in \eqref{eq:g}, we obtain superadditivity, which is preserved by averaging with nonnegative coordinates. Formula \eqref{eq:all} follows from \eqref{eq:kruskal}; \eqref{eq:atlabel} follows from $\psi(p)=e_p$ and $g_{\{p\}}(p)=0$.
\end{proof}

\begin{lemma}[Metric criterion for the lower bound]\label{lem:metriclower}
Under the stated assumptions on $\psi$, we have $\SMT_X(P)\geq(\sqrt3/2)\MST_X(P)$.
\end{lemma}
\begin{proof}
Let $T$ be an arbitrary finite competing tree connecting $P$. Root it at a vertex $a$, remove nonterminal leaves, and add formal leaves with zero-length edges for terminals at internal vertices. Then the leaves correspond to $P$. For a vertex $v$, denote by $B(v)$ the set of leaves of its subtree. Orient the edges away from the root. From \eqref{eq:lipG} we have
\[
 K L(T)\geq\sum_{uv\in E(T)}\big(G_{B(v)}(v)-G_{B(v)}(u)\big).
\]
In the sum, each internal vertex $v$ contributes a remainder $G_{B(v)}(v)-\sum_wG_{B(w)}(v)\geq0$, where $w$ ranges over its immediate children; at the root we additionally subtract $G_P(a)$. Therefore
\[
 KL(T)\geq\sum_{p\in P}G_{\{p\}}(p)-G_P(a)=\MST_X(P).
\]
Taking the infimum over competing trees proves the assertion.
\end{proof}

\section{Metric transfer principles}\label{sec:transfer}
For a fixed $L>0$, say that a metric space has property $\mathcal E_L$ if, for every finite $P\subset X$, $|P|\geq2$, there exists a map into $\Delta_P$ fixing the labels and $L$-Lipschitz with respect to $N_{b_P}$. By Lemma~\ref{lem:metriclower}, property $\mathcal E_{2/\sqrt3}$ implies the lower bound for the Steiner ratio. We are interested in this value of $L$, but the transfer lemmas hold for arbitrary $L>0$.

\begin{lemma}[Finite metric models]\label{lem:finite}
Suppose that for every finite $Q\subset X$ there exist metric spaces $Y_j$ and maps $f_j:Q\to Y_j$ such that
\[
 d_{Y_j}(f_j(x),f_j(y))\longrightarrow d_X(x,y)\quad(x,y\in Q).
\]
If $\sr(Y_j)\geq c$ for all spaces $Y_j$ used, then $\sr(X)\geq c$. If all $Y_j$ have property $\mathcal E_L$, then so does $X$.
\end{lemma}
\begin{proof}
For the first assertion take a finite competing tree $T$ on the vertex set $Q$ containing terminals $P$. For large $j$ the map $f_j$ is injective on $Q$. Transport the tree preserving its combinatorial structure. Its edge lengths converge to the original ones; the MST weight on $f_j(P)$ converges to the MST weight on $P$, since it is the minimum of finitely many continuous sums of distance-matrix entries. Passing to the limit in $L_{Y_j}(f_j(T))\geq c\,\MST_{Y_j}(f_j(P))$ and then taking infima proves the first assertion.

For the second assertion fix $P$ and consider $Q\supset P$. For large $j$ identify $f_j(P)$ with $P$. If two distance matrices differ by at most $\varepsilon$, their corresponding ultrametrics differ by at most $\varepsilon$: the maximum along any simple chain changes by at most this amount, as does the minimum over the chains. By formula~\eqref{eq:f}, every coefficient of a signed potential changes by at most $\varepsilon/2$. In particular, for $u,v\in\Delta_P$,
\begin{equation}\label{eq:normstability}
 |N_{b}(u-v)-N_{b'}(u-v)|\leq\varepsilon,
\end{equation}
since $\sum_{p\in P}|u_p-v_p|\leq2$.

Restrict the coordinate maps to $f_j(Q)$ and transport them to $Q$. Compactness of the finite product $\Delta_P^Q$ gives a convergent subsequence. In the limit, the values $e_p$ and the Lipschitz bound are preserved by~\eqref{eq:normstability}. Thus for every finite $Q\supset P$ all the required conditions are compatible. In the compact product $\Delta_P^X$ these conditions define closed subsets: the prescribed values on $P$ and one inequality for each pair $x,y$. They have the finite intersection property. By Tychonoff's theorem there exists a global map with the required properties.
\end{proof}

In particular, property $\mathcal E_L$ is inherited by isometric subspaces and preserved under isometric exhaustions and Gromov--Hausdorff convergence (pointed convergence is allowed for proper spaces). The same assertions hold for the lower bound on the Steiner ratio. Note that the maps $f_j$ need not be nonexpanding.

\subsection{Coverings and merging of labels}
For the Steiner ratio itself, the known covering theorem \cite{IT} suffices: a locally isometric covering $Y\to X$ of geodesic spaces implies $\sr(X)\geq\sr(Y)$. Indeed, lifting edges of a finite competing tree starting from its root preserves their lengths, while distances between lifted terminals are at least the original distances. Applying the lower bound on $Y$ and taking the infimum gives the assertion. To transfer a general coordinate map, we use a stronger property.

\begin{lemma}[Merging of labels]\label{lem:fold}
Let $(I,b)$ and $(J,\beta)$ be finite ultrametric spaces and $c:I\to J$ a surjection with $\beta(c(i),c(j))\leq b(i,j)$. If $(\Pi z)_a=\sum_{c(i)=a}z_i$, then $\Pi(\Delta_I)\subset\Delta_J$, and for $\sum_i z_i=0$,
\[
 N_\beta(\Pi z)\leq N_b(z).
\]
\end{lemma}
\begin{proof}
For the signed potential $f_B^\beta$, set $g=f_B^\beta\circ c$. The ultrametric inequality gives
\[
 g(i)\ne g(j)\ \Longrightarrow\ 2\max(|g(i)|,|g(j)|)\leq\beta(c(i),c(j))\leq b(i,j).
\]
Indeed, for opposite signs this follows from the definition of the minimum; for equal signs but different values, the distance to the opposite group cannot exceed the distance between the two labels, for otherwise both minima would coincide. By Tong's Corollary~2.2 $|\sum_i g(i)z_i|\leq N_b(z)$. The left-hand side is $|\sum_a f_B^\beta(a)(\Pi z)_a|$. Take the maximum over $B$.
\end{proof}

\begin{lemma}[Amenable covering]\label{lem:cover}
Let $\pi:Y\to X=Y/\Gamma$ be a regular locally isometric covering of geodesic spaces, with $\Gamma$ a countable amenable group of deck transformations. If $Y$ has property $\mathcal E_L$, then so does $X$.
\end{lemma}
\begin{proof}
Fix a finite $P\subset X$ and take a finite $Q\subset\pi^{-1}(P)$ containing a preimage of every label. We have
\[
 b_P(\pi(q),\pi(q'))\leq b_Q(q,q'),
\]
because projection of each chain does not increase its link lengths. By property $\mathcal E_L$, there is a coordinate map on $Y$ for $Q$. Applying Lemma~\ref{lem:fold} yields a map $Y\to\Delta_P$ with the required Lipschitz constant and value $e_{\pi(q)}$ at every point $q\in Q$. Compactness of the product $\Delta_P^Y$ and the finite intersection property give a single map $\phi:Y\to\Delta_P$ fixing the labels on all of $\pi^{-1}(P)$.

Let $m:\ell^\infty(\Gamma;\mathbb R)\to\mathbb R$ be a positive normalized right-invariant mean, whose existence is the classical amenability property. Define
\[
 \bar\phi_p(y)=m\bigl(\gamma\mapsto\phi_p(\gamma y)\bigr),\qquad p\in P.
\]
Positivity and linearity give $\bar\phi(y)\in\Delta_P$, and normalization preserves the prescribed values at every lift of a terminal. For each signed cut potential $f_B$ on $P$, linearity gives
\[
 \sum_p f_B(p)(\bar\phi_p(y)-\bar\phi_p(y'))
 =m\bigl(\gamma\mapsto\sum_p f_B(p)(\phi_p(\gamma y)-\phi_p(\gamma y'))\bigr).
\]
The function inside the mean has absolute value at most $L d_Y(y,y')$, since deck transformations are isometries. Positivity and normalization bound the absolute value of its mean by the same number. Maximizing over the cuts proves the desired bound for $\bar\phi$. Right invariance gives $\bar\phi(\eta y)=\bar\phi(y)$, so the map descends to $\psi:X\to\Delta_P$. Finally,
\[
 d_X(\pi y,\pi y')=\inf_{\gamma\in\Gamma}d_Y(y,\gamma y')
\]
by lifting a minimizing geodesic in $X$ and using the nonexpanding property of $\pi$. Taking the infimum in the upstairs estimate proves the downstairs bound.
\end{proof}
\begin{remark}
The invariant-mean argument does not require countability. More generally, it applies to a surjective nonexpanding quotient map with an isometric group action transitive on its fibers and the displayed quotient-distance identity. The existence of the invariant mean is the external amenability input.
\end{remark}
\section{Polyhedral spheres and boundaries of convex polyhedra}
\begin{theorem}[Polyhedral sphere]\label{thm:poly}
Under the premise of Theorem \ref{thm:main}, let $M$ be a compact Euclidean polyhedral surface homeomorphic to a sphere, with nonnegative concentrated curvature. Then $\sr(M)=\sqrt3/2$. Moreover, for every finite $P\subset M$, $|P|\geq2$, and every chosen geodesic realization of an MST on $P$, there exists a coordinate map
\[
 \psi:M\longrightarrow\Delta_P,\qquad \psi(p)=e_p,
 \qquad N_{b_P}(\psi(x)-\psi(y))\leq Kd_M(x,y),
\]
affine on the edges of this realization.
\end{theorem}
\begin{proof}
For the coordinate assertion, the case $P=\{p,q\}$ follows directly from the formula $\psi(x)=(1-t(x))e_p+t(x)e_q$, where $t(x)=\min\{1,d_M(p,x)/d_M(p,q)\}$. Henceforth assume $|P|\geq3$.

Choose an MST $A$ on $P$ and one minimizing segment for each edge. Geodesics exist by compactness and the intrinsic metric. We verify embeddedness: a conical vertex of positive curvature cannot lie in the interior of a minimizing segment, since one of the angles between its radial parts would be smaller than $\pi$. All interior points of the edges are regular. A terminal cannot lie inside an admissible segment, since its two subsegments give a strictly shorter bottleneck chain. Two segments with a common endpoint cannot cross transversely in their interiors: interchange the two initial paths from that endpoint at the crossing (they have the same length), then straighten the resulting corner to contradict minimality. If two segments $pq,rs$ with disjoint endpoints intersect transversely at an interior point $x$, set $a=d(p,x)$, $b=d(q,x)$, $c=d(r,x)$, $d=d(s,x)$. Relabel the endpoints and edges so that $a$ is the smallest of these four numbers. Local straightening of the broken paths in a flat neighborhood of $x$ gives $d(p,r)<a+c\leq c+d$ and $d(p,s)<a+d\leq c+d$. Thus the path $r,p,s$ consists of two edges strictly shorter than $rs$, ruling out admissibility of $rs$; tangential coincidence extends to the end of one of the edges, and a terminal in the interior of the other edge also rules out its admissibility. Hence $A$ is an embedded tree.

We first construct a finite geodesic triangulation adapted to the embedded tree $A$. Start from a finite Euclidean triangulation of $M$. At a regular point the finite mesh has a flat neighborhood in which its incident edges are straight; at a conical endpoint use a sufficiently small conical star, where a geodesic issuing from the apex is radial. A finite cover of each compact geodesic parameter interval by such neighborhoods, followed by a subdivision subordinate to that cover, gives finitely many straight pieces in the closed original triangles (pieces along their sides are allowed). In each original triangle introduce the supporting lines of all the pieces lying there, and mark the endpoints of the pieces, as well as the vertices of the induced planar subdivision. The resulting two-dimensional cells are convex polygons. On every common original edge insert the union of the marks from the two adjacent triangles, using the given arclength identification. Subdivide the sides of each cell at all the marks on them and join the successive resulting boundary vertices to a point in the interior of that cell. The resulting nondegenerate triangles cover the cell and agree along shared sides. Every prescribed piece is a union of new edges. Thus $A$ is a subcomplex of a finite Euclidean triangulation; its edges may have acquired extra vertices of degree two.

Cut $M$ along $A$. We show that its intrinsic metric completion $D$ is a polyhedral disk. In the adapted triangulation denote the number of subdivided tree edges by $k$. Form the cut complex by retaining the triangles and gluing across precisely the edges outside the tree. At a tree vertex the cyclic link is split at the incident tree edges into sectors, one for each incident tree edge; at all other vertices the cyclic link is unchanged. Thus the cut complex is a compact orientable surface with boundary: the vertex links are intervals or circles, and each open tree edge has two banks.

The dual graph of the cut complex is connected. Otherwise choose a nonempty proper union of its face components and mark the edges separating chosen from unchosen triangles in the original sphere. All marked edges belong to the tree. At each vertex the number of marked incident edges is even, since membership of the consecutive triangles changes an even number of times around the cyclic link. The marked set is nonempty by connectivity of the original dual graph. But a nonempty subgraph of a finite tree has a vertex of degree one, a contradiction.

If the original triangulation has $v$ vertices, $e$ edges and $f$ faces, the cut has $v-(k+1)+2k=v+k-1$ vertices, $e+k$ edges and $f$ faces. Its Euler characteristic is consequently $1$. It has nonempty boundary, and the classification of compact connected orientable surfaces with boundary gives $2-2g-r=1$, where $g$ is the genus and $r\geq1$ the number of boundary components. Hence $g=0$ and $r=1$, so it is a disk. For clarity, the metric on this finite cut complex is nondegenerate independently of the disk classification. Barycentrically subdivide the complex, so that each small simplex is determined by its chain of incident cells. For each vertex $u$ of this subdivision, the usual piecewise affine nodal function $h_u$ is $1$ at $u$ and $0$ at the other vertices. These functions agree on glued faces. Each is Lipschitz on each Euclidean small triangle, with a common finite constant $C$ for the finite family of functions and triangles. Along any finite chain of face segments their differences are therefore bounded by $C$ times the chain length. The nodal functions separate points: their positive coordinates determine the unique open simplex containing a point, and their values there are its barycentric coordinates. Thus distinct points have strictly positive chain distance. The chain distance is finite by connectivity; the maps from the finitely many closed triangles are nonexpanding, so the resulting metric space is compact. In particular its metric topology agrees with the finite complex topology (the continuous bijection from the compact topological complex to the metric space is a homeomorphism).

We now identify the finite cut complex, with its chain metric $d_c$, with the metric completion of $U=M\setminus A$ in the intrinsic metric $d_U$ of $U$. In a Euclidean polyhedral complex the intrinsic polyhedral metric is the infimum of the costs of finite chains of straight face segments joined at identified endpoints, where cost is the sum of their Euclidean lengths. Indeed each such chain is realized by a continuous piecewise straight path of length at most its cost in the chain metric, and the length of any path in that metric is at least the distance of its endpoints; hence the chain metric is a length metric. Use this description in the original complex as well as in the cut. The forgetful map from the cut to $M$ is nonexpanding, by projecting each chain, and is a bijection off the cut boundary onto $U$.

For $x\in U$ choose $0<r<d_M(x,A)$. For any $y,z\in B_M(x,r/4)$, every sufficiently near-minimal original face chain from $y$ to $z$ has cost less than $r/2$. All points along its straight pieces stay within distance $3r/4$ of $x$ and hence avoid $A$. Such a chain lifts to the cut without changing its cost: every segment lifts in its own triangle and successive endpoints have the same lift because they are off $A$. Taking the infimum and using nonexpansion of the forgetful map proves equality of the two distances on this ball. The inverse of the bijection over $U$ is therefore locally isometric. Every continuous rectifiable curve in $U$ lifts preserving length (subdivide its compact parameter interval into these neighborhoods); it follows that $d_c\leq d_U$ on the lifted copy of $U$.

For the other inequality take any finite face chain in the cut with endpoints off its boundary. Approximate each of its joins by points off the boundary in the relevant incident faces. At a join in a face interior this needs no change; at an open uncut edge use a common nearby interior point of the edge. At a cut boundary edge use interior points in its one incident face. At a vertex, the incident faces of the particular cut occurrence form an interval or a circle in its link. The faces of the incoming and outgoing pieces can thus be joined by a finite sequence of incident faces across uncut edges. On these edges choose points arbitrarily close to the vertex but different from it, joining them within the intervening triangles. All these connections may be taken to have arbitrarily small total length and to avoid the cut boundary: if a straight connection lies on a forbidden side, first detour through an arbitrarily nearby interior point of that same triangle. Likewise, between the adjusted ends of each original straight piece use an interior detour if necessary. The first and last endpoints are kept fixed. Since there are only finitely many pieces and joins, the added length can be made smaller than any prescribed positive number. Projecting the perturbed path to $U$ gives $d_U\leq d_c$. This proves equality on the complement. The off-boundary points are dense in the cut, since every point is a limit of interior points of one of its incident triangles; the cut is compact by the preceding chain-metric argument and is therefore complete. This proves the claimed identification with the intrinsic completion.

The interior of $D$ has nonnegative curvature, and interior points of its boundary sides have half-plane neighborhoods. Extra subdivision vertices in the interior of a bank have angle $\pi$ and are not counted as polygonal corners: each complete bank of an original MST edge is treated as one side. Angles at the ends of the cut may equal $2\pi$, as allowed in Lemma \ref{lem:NI}.

Denote the gluing map by $\pi:D\to M$, the set of boundary vertices by $V$, and their labels by $\lambda(v)=\pi(v)\in P$. There are two copies of each edge of $A$ on the boundary, giving $2(|P|-1)$ sides in total. Set $b=b_P$. Since $\pi$ is nonexpanding, we have
\[
 d_D(v,w)\geq d_M(\lambda(v),\lambda(w))\geq b(\lambda(v),\lambda(w)).
\]
On each side both inequalities become equalities because its image is an admissible edge of $A$. Applying the ultrametric inequality to the vertex labels of every path, we obtain $b_D(v,w)\geq b(\lambda(v),\lambda(w))$. At the endpoints of each side $d_D=b_D$, so all sides are admissible in $D$.

Apply Lemma \ref{lem:NI}. The contraction $F:D\to D'$ preserves the boundary vertices, the arclength parameter of the sides, and the MST weight on $V$. By Lemma \ref{lem:preserve} it also preserves $b_D$. Thus $d_{D'}(F(v),F(w))\geq b(\lambda(v),\lambda(w))$, with equality at the endpoints of every side. Applying Lemma \ref{lem:Tong} to $D'$ with labels from $P$, we obtain a map $\varphi:D'\to\Delta_P$. The composition $\varphi\circ F$ agrees on the paired banks of every cut edge because both traces have the form $(1-t)e_p+te_q$. The values on all copies of each terminal are identical. Therefore the composition descends to a map $\psi:M\to\Delta_P$.

To prove the global Lipschitz bound, fix $x,y\in M$ and $\varepsilon>0$. Choose a finite original face chain from $x$ to $y$ with cost at most $d_M(x,y)+\varepsilon$. Each straight piece lifts in its own cut triangle with cut distance no greater than its Euclidean length. The two lifts of a join need not be the same point of $D$, but they have the same image in $M$, so the already descended map $\psi$ takes the same value at that join. Apply the estimate for $\varphi\circ F$ to each lifted piece and sum using the triangle inequality for $N_b$. This gives
\[
 N_b(\psi(x)-\psi(y))\leq K(d_M(x,y)+\varepsilon).
\]
Letting $\varepsilon\downarrow0$ proves the desired inequality on $M$. The traces on $A$ are affine by construction. This argument uses no finiteness assumption on the intersections of an arbitrary minimizing segment with the cut.

By Lemma \ref{lem:metriclower} we now have $\sr(M)\geq\sqrt3/2$. The upper bound is given by a sufficiently small equilateral triangle in a regular region of the surface: an embedded Euclidean chart may be chosen so that all minimizing paths between points of a small interior disk remain in the chart (leaving the chart would cost more than the straight segment). Its Euclidean Fermat star gives the required upper bound.
\end{proof}

\section{Euclidean cones: affine traces without auxiliary labels}\label{sec:cones}
Let $C_\alpha$ be the completion of the polar metric $dr^2+r^2d\theta^2$, with $\theta\in\R/\alpha\mathbb Z$ and $0<\alpha\leq2\pi$. Its apex is $o$. For non-apex points of radii $r,s$ the distance squared is $r^2+s^2-2rs\cos\delta$, where $\delta$ is their least angular separation (at most $\alpha/2$). A minimizing segment stays within the radial ball of radius $\max(r,s)$: its planar development is a straight chord, with the radial case (including passage through $o$) following directly.

\begin{theorem}[Affine traces on a cone]\label{thm:cone}
Under the premise of Theorem~\ref{thm:main}, on $C_\alpha$ the assertion of Theorem~\ref{thm:poly} about probability coordinates and affine traces holds for every finite terminal set and every fixed geodesic realization of its MST.
\end{theorem}
\begin{proof}
Fix the terminal set $P$ and a realization $A$. For $R$ large take the polygonal disk $D_R$ bounded by eight consecutive chords joining the points $(R,j\alpha/8)$, $j=0,\ldots,7$. Equivalently, glue eight isosceles triangles with radial sides $R$ and apex angle $\alpha/8$ cyclically around $o$. The disk contains the entire radial ball of radius $R\cos(\alpha/16)$. Its boundary angles at the eight corners are $\pi-\alpha/8$ and the angle at its interior apex is $\alpha$.

The metric double $M_R=D_R^+\cup_{\partial D_R}D_R^-$ is a polyhedral sphere of nonnegative curvature: its two apex angles are $\alpha$, the angles at the identified polygon corners are $2\pi-\alpha/4$, and elsewhere the angle is $2\pi$. Folding onto one sheet is nonexpanding, so the sheet is isometrically embedded in the double for its own intrinsic metric. On the radial ball of radius $R\cos(\alpha/16)$ the intrinsic metric of the sheet agrees with the cone metric. Indeed a cone minimizer stays in that ball, and every curve in the sheet is a curve in the cone.

Take $R$ sufficiently large to contain $P$ and $A$ in this ball. The terminal distances and the lengths of the chosen edges agree exactly in $C_\alpha$ and $M_R$; the chosen segments thus form a geodesic MST in $M_R$. Apply Theorem~\ref{thm:poly} and restrict the resulting map to the ball in the first sheet. It has the required Lipschitz bound in the fixed norm $N_{b_P}$ and the exact prescribed traces. As $R\to\infty$, these balls exhaust the cone. Every finite family of constraints on the values of the map (including values prescribed at points of $A$) is therefore feasible. Compactness of $\Delta_P^{C_\alpha}$ in the product topology, as in Lemma~\ref{lem:finite}, yields the global map with the same constraints.
\end{proof}
This double construction avoids additional terminal labels and the auxiliary-label projection of a direct cone construction. No claim is made about a common affine map on all possible geodesic realizations simultaneously.

\section{Passage to compact convex bodies}
In what follows, $K\subset\R^3$ is a compact convex body with nonempty interior, $M=\partial K$, and $d_M$ is the intrinsic metric. Choose inscribed convex polyhedra $K_j\subset K$ with nonempty interior, converging to $K$ in Hausdorff distance. For example, take convex hulls of increasingly dense finite nets in $K$, including four fixed affinely independent points. Set $M_j=\partial K_j$, $d_j=d_{M_j}$, and $\delta_j=d_H(K_j,K)\to0$. Denote the nearest-point Euclidean projection onto $K_j$ by $\pi_j$.

\begin{lemma}[Convergence of intrinsic distances]\label{lem:distconv}
For any $x,y\in M$, we have
\[
 \pi_j(x),\pi_j(y)\in M_j,\qquad
 d_j(\pi_j(x),\pi_j(y))\leq d_M(x,y),\qquad
 \lim_{j\to\infty}d_j(\pi_j(x),\pi_j(y))=d_M(x,y).
\]
\end{lemma}
\begin{proof}
Since $K_j\subset K$, a point $x\in M$ does not belong to the interior of $K_j$. Hence its nearest projection lies in $M_j$, and $|\pi_j(x)-x|\leq\delta_j$. Euclidean metric projection onto a closed convex set is nonexpanding. Indeed, for projections $a,b$ of points $x,y$, the variational inequalities $\langle x-a,b-a\rangle\leq0$ and $\langle y-b,a-b\rangle\leq0$ yield $|a-b|^2\leq\langle a-b,x-y\rangle$. Consequently, projection does not increase the lengths of curves on $M$, and their images lie in $M_j$. This gives the inequality for intrinsic distances.

Note also that every point $z\in M_j$ lies at Euclidean distance at most $\delta_j$ from $M$. Indeed, let $u$ be the outward unit normal to a supporting plane of $K_j$ at $z$. For the support functions $h_L(u)=\max_{w\in L}\langle w,u\rangle$ we have $h_K(u)\leq h_{K_j}(u)+\delta_j$. Since $\langle z,u\rangle=h_{K_j}(u)$, the ray $z+tu$, $t\geq0$, exits $K$ no later than $t=\delta_j$; its last point in $K$ lies in $M$.

To prove the reverse limiting inequality, choose a subsequence realizing the lower limit of the distances, and minimizing curves between $\pi_j(x)$ and $\pi_j(y)$ in $M_j$. Their lengths do not exceed $d_M(x,y)$; parametrize them on $[0,1]$ at constant speed. They are equicontinuous in the Euclidean metric and lie in the compact set $K$. By Arzel\`a--Ascoli a subsequence converges uniformly to a curve $\gamma$. By the preceding paragraph, $\gamma$ lies in $M$ and its endpoints are $x,y$. Lower semicontinuity of length (from the definition of length as the supremum of partition sums) gives
\[
 d_M(x,y)\leq\ell(\gamma)\leq
 \liminf_{j\to\infty} d_j(\pi_j(x),\pi_j(y)).
\]
Together with the upper bound already proved, this completes the proof.
\end{proof}
This argument directly establishes the required convergence of intrinsic metrics of convex surfaces. For compactness of $M$ in the intrinsic metric, one may use radial parametrization: if $\overline B(0,r)\subset K\subset\overline B(0,R)$, then the Minkowski functional $g_K$ is $1/r$-Lipschitz and satisfies $g_K\geq1/R$ on the unit sphere. Hence the map $u\mapsto u/g_K(u)$ is Lipschitz in the Euclidean metric and transforms lengths of spherical curves by a bounded factor. It maps the unit sphere surjectively onto $M$, continuously also with respect to the intrinsic metrics. In particular, $d_M$ is finite and $M$ is compact. In Lemma \ref{lem:distconv} the convergence is even uniform on $M\times M$: the functions $(x,y)\mapsto d_j(\pi_j(x),\pi_j(y))$ are equicontinuous with respect to $d_M$ and converge pointwise to the continuous function $d_M$.

By Theorem~\ref{thm:poly} the surfaces $M_j$ have property $\mathcal E_{2/\sqrt3}$. Lemmas~\ref{lem:distconv} and~\ref{lem:finite} give the same property for $M$. In particular, $\sr(M)\geq\sqrt3/2$. For the upper bound we may use the general result on regular tangent cones proved below.

\section{Unbounded convex surfaces}\label{sec:unbounded}
Let $K\subsetneq\R^3$ now be an arbitrary convex set with nonempty interior. Replacing $K$ by its closure changes neither its interior nor its boundary. Henceforth assume that $K$ is closed. We do not assume that $K$ is bounded or that its boundary is connected. On each connected component $M$ of the boundary, consider the intrinsic metric. The following lemma, in particular, establishes that this metric is finite.

\begin{lemma}[Local rectifiable connectedness]\label{lem:localrect}
For a closed convex set $K\subsetneq\R^3$ with nonempty interior, every point $p\in\partial K$ has a relative neighborhood all of whose points can be joined to $p$ by rectifiable curves on $\partial K$. Thus the connected components of $\partial K$ coincide with the rectifiable path components.
\end{lemma}
\begin{proof}
Choose $c\in\operatorname{Int}K$ and $r>0$ so that $\overline B(c,r)\subset K$. The Minkowski functional of $K-c$ is defined by
\[
 \mu(v)=\inf\{s>0:v\in s(K-c)\}.
\]
It is finite, nonnegative, positively homogeneous, and subadditive; in particular, $\mu(v)\leq |v|/r$. Applying subadditivity in both directions gives $|\mu(v)-\mu(w)|\leq |v-w|/r$. Closedness of $K$ and inclusion of the ball imply the equalities
\[
 K-c=\{v:\mu(v)\leq1\},\qquad
 \operatorname{Int}(K-c)=\{v:\mu(v)<1\}.
\]
Indeed, if $\mu(v)<1$, the point $v$ belongs to $s(K-c)$ for some $s<1$, whence $v+(1-s)B(0,r)\subset K-c$. If $v$ is an interior point, then $(1+\varepsilon)v\in K-c$ for sufficiently small $\varepsilon>0$, so $\mu(v)<1$. The equality for the closed set follows from the definition and closedness when $\mu(v)=1$.

In particular, $\mu(p-c)=1$. In a sufficiently small open Euclidean ball $B(p,\eta)$ we have $\mu(x-c)>1/2$. The map
\[
 \rho(x)=c+\frac{x-c}{\mu(x-c)}
\]
is Lipschitz on this ball, takes values in $\partial K$, and fixes the points of $\partial K\cap B(p,\eta)$. For every such point $q$, the image of the segment $[p,q]$ under $\rho$ is a rectifiable curve joining $p$ to $q$ on the boundary. Consequently, each rectifiable path component is open in $\partial K$. Its complement is also open as a union of the other components. Each such component is connected, so the rectifiable path components coincide with the connected components.
\end{proof}

\subsection{Exact stabilization of intrinsic distances}
Choose the origin in the interior of $K$ and for sufficiently large $R$ set
\[
 K_R=K\cap\overline B(0,R),\qquad M_R=\partial K_R.
\]
The set $K_R$ is a compact convex body with nonempty interior; in the open ball $B(0,R)$ its boundary coincides with the original boundary:
\begin{equation}\label{eq:localboundary}
 M_R\cap B(0,R)=\partial K\cap B(0,R).
\end{equation}

\begin{lemma}[Stabilization of distances]\label{lem:stabilize}
Let $x,y$ belong to one connected component $M$ of the boundary of $K$. If
\[
 R>\max\{|x|,|y|\}+d_M(x,y),
\]
then $x,y\in M_R$ and $d_{M_R}(x,y)=d_M(x,y)$.
\end{lemma}
\begin{proof}
Set $d=d_M(x,y)$; by Lemma \ref{lem:localrect} this number is finite. Choose $\varepsilon>0$ so that $|x|+d+\varepsilon<R$. There exists a rectifiable curve on $M$ from $x$ to $y$ of length less than $d+\varepsilon$. For every point $z$ of this curve, $|z|\leq|x|+d+\varepsilon<R$, so by \eqref{eq:localboundary} the curve lies on $M_R$. Letting $\varepsilon\downarrow0$, we obtain $d_{M_R}(x,y)\leq d$.

Every curve on $M_R$ from $x$ to $y$ reaching the sphere of radius $R$ has length at least $R-|x|>d$. In particular, nearly minimizing curves of length less than $d+\varepsilon<R-|x|$ cannot reach this sphere. By \eqref{eq:localboundary} they lie on $\partial K$, specifically in component $M$ because they contain $x$. Consequently, $d\leq d_{M_R}(x,y)+\varepsilon$ for all sufficiently small $\varepsilon>0$. Passing to the limit gives the reverse inequality.
\end{proof}

In particular, if $W\subset M$ is finite, then whenever
\begin{equation}\label{eq:Rfinite}
 R>\max_{w\in W}|w|+\operatorname{diam}_{d_M}W
\end{equation}
all pairwise distances between points of $W$ in $M_R$ and $M$ coincide. Thus every finite metric configuration on an unbounded convex surface is realized isometrically on some compact convex surface.

By Lemma~\ref{lem:finite}, exact stabilization transfers property $\mathcal E_{2/\sqrt3}$ from compact convex surfaces to every component of an unbounded convex boundary. It also transfers the lower bound without requiring existence of a Steiner minimum tree. This direct proof for convex boundaries is independent of the totally convex exhaustion used below for general Alexandrov spaces.

\section{Compact Alexandrov spaces}\label{sec:compact}
\subsection{The spherical topological type}
There is also a shorter route for the spherical topological type, used in the joint formal reduction below. By the polyhedral approximation theorem \cite[Theorem~10.5]{KLP}, a closed Alexandrov surface of nonnegative curvature is a Gromov--Hausdorff limit of homeomorphic polyhedral surfaces with nonnegative curvature. In particular, for a sphere all the approximants are polyhedral spheres. Their intrinsic metrics come from finite Euclidean triangulations with angle sums at most $2\pi$ (see the construction following that theorem). Theorem~\ref{thm:poly} supplies property $\mathcal E_{2/\sqrt3}$ on each approximant, and Lemma~\ref{lem:finite} transfers this property to the limit. The following direct convex-realization argument gives another proof.

Alexandrov's convex realization theorem \cite{Alex} asserts that every compact Alexandrov surface of nonnegative curvature homeomorphic to a sphere is isometric to the boundary of a compact convex body in $\R^3$ with its intrinsic metric, or to the double of a compact planar convex region with nonempty relative interior. In the nondegenerate case the preceding section applies.

Let $D\subset\R^2$ now be a compact convex region with nonempty interior and $X=D^+\cup_{\partial D}D^-$ its metric double. Consider the prisms $K_\varepsilon=D\times[-\varepsilon,\varepsilon]$. For a point $x^+$ choose $(x,\varepsilon)$, for a point $x^-$ choose $(x,-\varepsilon)$; for a point on the common boundary choose one of the two options and fix it. On a single sheet, distances in both metrics are Euclidean. For points on different sheets,
\[
 d_X(x^+,y^-)=\inf_{z\in\partial D}(|x-z|+|z-y|).
\]
Any curve joining the corresponding points on the boundary of the prism reaches the lateral surface; projecting onto the plane gives the lower bound $d_X(x^+,y^-)$. The reverse bound with error $2\varepsilon$ follows from two segments on the top and bottom faces and a vertical segment above $z$. The formula remains valid when one of the points lies on the common boundary: then the distance in the double equals the Euclidean distance, and the choice of sheet changes the estimate by at most $2\varepsilon$.

Thus the maps of finite configurations to prism boundaries have distance error at most $2\varepsilon$. By Lemma~\ref{lem:finite}, $X$ has property $\mathcal E_{2/\sqrt3}$. Hence this property holds for all Alexandrov spheres of nonnegative curvature.

\subsection{Other closed surfaces}
A two-dimensional Alexandrov space without boundary is a topological surface. Nonnegativity of the curvature measure and the Gauss--Bonnet formula imply that a compact such surface has nonnegative Euler characteristic. Thus the possible types are the sphere, projective plane, torus, and Klein bottle; in the latter two cases the metric is flat, since the total curvature measure is zero and the measure itself is nonnegative. See also the classification in \cite[Introduction]{RV}.

If $X$ is a projective plane, its two-sheeted universal cover $\widetilde X$ with the lifted intrinsic metric is an Alexandrov sphere of nonnegative curvature (by local isometry, completeness, and the globalization theorem). The deck group is finite. Lemma~\ref{lem:cover} gives property $\mathcal E_{2/\sqrt3}$ on $X$.

For a torus or Klein bottle, the universal cover is the Euclidean plane. It has property $\mathcal E_{2/\sqrt3}$ by the spherical case already treated: every finite configuration in the plane lies in a closed Euclidean disk, which is isometrically embedded in its double. Lemma~\ref{lem:finite} transfers the property from these doubles to the plane. The torus group is isomorphic to $\mathbb Z^2$, and the Klein bottle group contains such a subgroup of index two. Both groups are amenable. Lemma~\ref{lem:cover} applies again.

\subsection{Boundary}
Let $X$ be a compact two-dimensional Alexandrov space of nonnegative curvature with nonempty boundary. By Perelman's doubling theorem \cite[Theorem 5.2]{Per}, the metric double $DX=X^+\cup_{\partial X}X^-$ belongs to $\operatorname{Alex}^2(0)$ and has no boundary. Each copy of $X$ is isometrically embedded in $DX$: the folding retraction onto it is nonexpanding. By what we have proved, $DX$ has property $\mathcal E_{2/\sqrt3}$, and hence so does $X$.

This proves Theorem~\ref{thm:extension} for all compact spaces of the class under consideration. Note that for every finite $P\subset X$ we even have $\SMT_{DX}(P)=\SMT_X(P)$: one inequality follows from inclusion, the other from the folding retraction.

\section{Noncompact spaces}\label{sec:noncompact}
Let $X\in\operatorname{Alex}^2(0)$ be noncompact and without boundary. We use the theorem on totally convex exhaustion (cf. \cite[Propositions 2.1, 2.2]{CDMpre}, \cite[Appendix A]{CDM}). For a fixed $o\in X$, the function
\[
 h(x)=\lim_{t\to\infty}\bigl(t-d_X(x,S(o,t))\bigr),\qquad S(o,t)=\{y:d_X(o,y)=t\},
\]
is convex along geodesics and $1$-Lipschitz; the sets $X_c=\{h\leq c\}$ are compact and totally convex. The sign of the function here is opposite to that in \cite{CDMpre}, so their superlevel sets are replaced by sublevel sets. In particular, $X_c$ exhaust $X$. For sufficiently large $c$ they contain an open two-dimensional ball, by continuity of $h$. Hence they are two-dimensional. Total convexity gives
\[
 d_{X_c}(x,y)=d_X(x,y)\quad(x,y\in X_c),
\]
and triangle comparison is inherited from $X$. Consequently, $X_c$ are compact spaces in the class $\operatorname{Alex}^2(0)$, possibly with boundary. By the result of the preceding section they have property $\mathcal E_{2/\sqrt3}$. Lemma~\ref{lem:finite}, applied to the exact finite models in $X_c$, transfers the property to $X$.

If the original noncompact space has boundary, first apply the doubling theorem, which does not require compactness. The double is complete, noncompact, and without boundary; each copy of the original space is isometrically embedded in it. The result for spaces without boundary and inheritance of $\mathcal E_{2/\sqrt3}$ complete the proof of Theorem~\ref{thm:extension}.

\section{Sharpness of the constant and consequences}
Theorem~\ref{thm:extension} and Lemma~\ref{lem:metriclower} already imply $\sr(X)\geq\sqrt3/2$ for every $X\in\operatorname{Alex}^2(0)$.

For the reverse bound use the existence of a regular point $o$ in a two-dimensional Alexandrov space \cite{BGP,BBI}. At such a point the tangent cone is isometric to $\R^2$, that is, as $r\to0+$, the pointed spaces $(X,r^{-1}d_X,o)$ converge to $(\R^2,d_{\mathrm{Euc}},0)$ in the pointed Gromov--Hausdorff sense. In the plane choose three points $a_1,a_2,a_3$ on the unit circle forming an equilateral triangle. By convergence, there exist corresponding points $p_i(r)\in X$ such that
\[
 d_X(o,p_i(r))=r+o(r),\qquad d_X(p_i(r),p_j(r))=\sqrt3r+o(r)\quad(i\ne j).
\]
For sufficiently small $r$ the points are pairwise distinct. The star centered at $o$ gives $\SMT_X(\{p_i(r)\})\leq3r+o(r)$, while $\MST_X(\{p_i(r)\})=2\sqrt3r+o(r)$. Hence
\[
 \sr(X)\leq\limsup_{r\to0+}\frac{3r+o(r)}{2\sqrt3r+o(r)}=\frac{\sqrt3}{2}.
\]
This completes the proof of Theorem~\ref{thm:main}.

\begin{remark}
The result on convex surfaces also follows directly from the classical theorem that the boundary of a closed convex set with nonempty interior, endowed with the intrinsic metric on a connected component, is a complete Alexandrov surface of nonnegative curvature \cite{Alex,BBI}. For a nonclosed convex set with nonempty interior, its boundary coincides with the boundary of its closure. Flat cones of total angle $0<\alpha\leq2\pi$ are two-dimensional Alexandrov spaces of nonnegative curvature, and their stronger trace statement was obtained in Section~\ref{sec:cones}.
\end{remark}
\begin{remark}
Even if $X$ has nonempty boundary, it has two-dimensional regular points; hence the upper bound applies without additional assumptions. In dimension one, universal equality with $\sqrt3/2$ is false: for instance, the Steiner ratio of an interval is one.
\end{remark}

\section{An exact test configuration on a cone}
Set $\beta=\alpha/8$, $s=\sin\beta>0$, $c=\cos\beta>0$. In polar coordinates choose
\[
 A=(c+\sqrt3s,0),\quad B=(1,\beta),\quad C=(1,-\beta),
 \quad F=(c+s/\sqrt3,0).
\]
All pairwise angular distances between these four points are at most $2\beta=\alpha/4<\alpha/2$ and equal the differences of the chosen angles. Hence by the polar distance formula their distances coincide exactly with the distances in the Euclidean development
\[
 A'=(c+\sqrt3s,0),\quad B'=(c,s),\quad C'=(c,-s),\quad F'=(c+s/\sqrt3,0).
\]
In particular,
\[
 d(A,B)=d(B,C)=d(C,A)=2s,\qquad
 d(F,A)=d(F,B)=d(F,C)=\frac{2s}{\sqrt3}.
\]
Thus $\MST(\{A,B,C\})=4s$, and the star centered at $F$ gives $\SMT(\{A,B,C\})\leq 2\sqrt3s$. This gives the upper bound $\sr(C_\alpha)\leq\sqrt3/2$ independently of the extension theorem. Under the premise of Theorem~\ref{thm:main}, Theorem~\ref{thm:cone} and Lemma~\ref{lem:metriclower} show that equality holds for this terminal set.

\section{Scope of the reduction and formal verification}
The common argument is the polyhedral-sphere construction. The general ratio and extension theorem follow from metric transfer principles; the cone doubling and finite stabilization results preserve additional information from the direct convex-surface argument. We use Naya--Innami's published compression construction and Tong's disk theorem, including the repeated-label and tight-side assertions; we do not substitute the planar Steiner ratio theorem for these stronger inputs. Tong reports a Lean formalization in Appendix~A of \cite{Tong}, with source release v0.32.0 \cite{TongLean}. The reported verification of that release is not an independent verification by the present authors. \par\medskip\noindent\textit{Status of the machine verification (31 December 2026).}
\begin{sloppypar}
The joint formalization in Lean 4.19.0 with Mathlib v4.19.0 contains the kernel-checked reduction theorem \texttt{fullCBBTwoLiteralEndpointJoint}. Its conclusion is simultaneously property $\mathcal E_{2/\sqrt3}$ and $\sr(X)=\sqrt3/2$. The class \texttt{CBBTwoJoint} is defined concretely by completeness, local compactness, geodesicity, Hausdorff dimension two, and the global four-point comparison-angle condition for curvature $\geq0$. Absence of boundary is represented by topological plane neighbourhoods. The theorem explicitly takes Tong's interface \texttt{TongInput}, the geometric Naya--Innami interface \texttt{NIImmersedSourceJoint}, the Euler formula \texttt{SphereEuler}, disk recognition \texttt{FiniteDiskRecognition}, and five standard geometric inputs \texttt{LiteralStandardCBBJoint}: spherical polyhedral approximation by finite glued Euclidean triangles; classification of closed surfaces and their locally isometric covers; metric doubling; compact totally convex sublevels of an exhaustion function; and a regular Euclidean tangent in the pointed Gromov--Hausdorff approximation sense. Relevant sources are \cite[Theorem~2.44 and \S~1.3]{Hatcher}, \cite[Theorem~4.1]{AC}, \cite[\S~2]{Black}, \cite[Theorem~10.5 and Corollary~6.6]{KLP}, \cite[Introduction]{RV}, \cite[Theorem~5.2]{Per}, \cite[Propositions~2.1--2.2]{CDMpre}, and \cite[Theorem~10.6]{BGP}. In Lean, the existence of a finite nonnegatively curved polyhedral sphere and its precise triangle-gluing model are constructed; the invariant means for the relevant deck groups, the quotient distance formula, compactness of the double, cofinality and the induced geometry of the exhaustion, and the choice of finite samples at the regular tangent are proved. The variant \texttt{fullCBBTwoLiteralLocalTongJoint} supplies the Tong parameter by the checked declaration \texttt{disk\_coordinates} (\texttt{localTong}) of the pinned release \cite{TongLean}.

On a finitely triangulated polyhedral sphere the chosen geodesic MST, its geometric slit and intrinsic completion, the boundary banks, and the analytic gluing are combined in the checked declarations \texttt{actualSphereJoint}, \texttt{actualSphereExtensionJoint}, and \texttt{actualSphereRatioCompleteJoint}. The two-terminal affine extension is checked separately. For the explicit Euclidean cone model, \texttt{coneTraceAllJoint} establishes the additional prescribed-trace statement for every $0<\alpha\leq2\pi$ and all $|P|\geq2$; the metric is identified with the sector-chain distance and the ordinary rectifiable intrinsic completion of the punctured cone. The declarations \texttt{coneExactExtensionJoint} and \texttt{coneExactRatioJoint} establish the simultaneous extension and the sharp ratio directly on this model, with the same explicit disk, Euler, Naya--Innami and Tong inputs. The direct convex-surface metric arguments are also checked: \texttt{convexRectIntrinsicConvergenceJoint}, \texttt{convexRectUniformJoint}, \texttt{convexIntrinsicCompactJoint}, \texttt{finiteHullApproxJoint}, \texttt{convexComponentTimedJoint}, and \texttt{convexRectStabilizationJoint} establish respectively pointwise and uniform convergence, compactness, finite convex-hull approximation, local rectifiable connectivity and exact stabilization (with the interior origin as in the proof).

The dependency audits for the joint theorems and adapters list only the standard axioms \texttt{propext}, \texttt{Classical.choice}, and \texttt{Quot.sound}; no \texttt{sorryAx} occurs. The Naya--Innami interface is specified by the boundary-preserving compression, a finite simplicial triangulation by diagonals, and the locally isometric immersion of the flat disk \cite[Lemmas~10--25]{NI}. The checked adapters derive rooted splitting and noncrossing of diagonals, compactness of the faces, equality of the intrinsic metric with the infimum of finite chain lengths, global nonexpansion of the development, inverse face charts and exact seams, and preservation of distances and parametrizations on boundary sides. These statements are not additional unproved premises of the reduction. This verifies the conditional implication from the enumerated geometric and topological interfaces; it does not assert machine proofs of the external results themselves or a complete machine identification of their original statements with the stated interfaces. The result is thus a verified reduction conditional upon explicit standard geometric hypotheses, not an unconditional verification of all the results of the paper or a proof from the two bare Tong and Naya--Innami statements alone. The fixed constant $2/\sqrt3$ is verified; the general-constant formulations of the transfer lemmas in the text are mathematical generalizations. The audited mathematical revision has Git blob \texttt{9274370c4c5c8203beb7d1585319dea881476b6e}. The alternative spherical approximation paragraph and this verification note document the route of the joint proof.
\end{sloppypar}

The ratio upper bound is independent of the disk extension theorem; the lower bound and simultaneous extension are stated subject to it. The prescribed-trace statement is proved only in the special cases identified in Theorems~\ref{thm:poly} and~\ref{thm:cone}.

\end{document}